\documentclass[11pt,a4paper]{article}
\usepackage[hmargin=23mm,vmargin=21mm]{geometry}
\usepackage[T1]{fontenc}
\usepackage{lmodern,amsmath,amssymb,amsthm,microtype}
\usepackage{xcolor}
\definecolor{ink}{RGB}{28,59,89}
\usepackage[colorlinks=true,linkcolor=ink,citecolor=ink,urlcolor=ink]{hyperref}
\newcommand{\articletitle}{A unified complete $t$-intersection theorem\\for multiply intersecting families}
\hypersetup{pdftitle={A unified complete t-intersection theorem for multiply intersecting families},
            pdfauthor={Andrey Kupavskii and Yakov Shubin}}
\newtheorem{theorem}{Theorem}[section]
\newtheorem{lemma}[theorem]{Lemma}
\newtheorem{claim}[theorem]{Claim}
\numberwithin{equation}{section}
\newcommand{\F}{\mathcal F}
\newcommand{\G}{\mathcal G}
\newcommand{\K}{\mathcal K}
\newcommand{\HH}{\mathcal H}
\newcommand{\E}{\mathbb E}
\newcommand{\Prb}{\mathbb P}
\title{\articletitle}
\author{Andrey Kupavskii\thanks{\raggedright Moscow Institute of Physics and Technology,
Saint-Petersburg State University, Innopolis University.
E-mail~\href{mailto:kupavskii@ya.ru}{\texttt{kupavskii@ya.ru}}.},
\quad Yakov Shubin\thanks{\raggedright Moscow Institute of Physics and Technology.
E-mail~\href{mailto:shubin.yakoff@gmail.com}{\texttt{shubin.yakoff@gmail.com}}.}}
\makeatletter
\renewcommand{\@maketitle}{%
  \begin{center}
  {\LARGE\bfseries\@title\par}
  \vspace{.7em}
  {\large\@author\par}
  \end{center}}
\makeatother
\date{}

\begin{document}
\setlength{\abovedisplayskip}{7pt plus 2pt minus 2pt}
\setlength{\belowdisplayskip}{7pt plus 2pt minus 2pt}
\maketitle

\begin{abstract}
We say that a family $\mathcal F$ of sets is $r$-wise $t$-intersecting if $|F_1\cap \ldots\cap F_r|\ge t$ for any $F_1,\ldots, F_r \in \mathcal F$. 
How large can such family $\mathcal F$ be? This question was asked for families $\mathcal F\subset {[n]\choose k}$, as well as for families in $2^{[n]}$ equipped with the $p$-biased measure.  The $r=2$ case corresponds to the classical topic of $t$-intresecting families. In all cases, the prospective extremal examples are the so-called Frankl families. 

In this paper, we give a short unified proof that confirms that these families are indeed extremal. The proof works for all $r\ge 2$ and all $t$, and for both the uniform measure (with $n> 2k-t$) and $p$-biased measure (with $p\le 1/2$). In particular, it gives probably the simplest known proof of the famous Ahlswede--Khachatrian theorem.
\end{abstract}

\section{Introduction}

Let \(r\ge2\) and \(n\ge t\ge1\) be integers and write
\([n]=\{1,\ldots,n\}\). For a finite set \(X\), let \(2^X\)
and \(\binom Xk\) denote the families of all subsets and all
\(k\)-element subsets of \(X\), respectively.
A family \(\F\subseteq 2^{[n]}\) is \emph{\(r\)-wise \(t\)-intersecting} if
\[
    |F_1\cap\cdots\cap F_r|\ge t
    \qquad\text{for all }F_1,\ldots,F_r\in\F.
\]
Here and throughout, the sets \(F_1,\ldots,F_r\) need not be distinct.

For \(r=2\) we recover the classical
notion of \(t\)-intersecting families. The Erd\H{o}s--Ko--Rado
theorem~\cite{EKR}, one of the cornerstones of extremal combinatorics,
states that for $n\ge 2k$ an intersecting family in ${[n]\choose k}$ has size at most ${n-1\choose k-1}$. They also showed that a  \(t\)-intersecting family in \(\binom{[n]}k\) has size
at most \(\binom{n-t}{k-t}\) for \(n\) sufficiently large in terms
of \(k\) and \(t\). Frankl~\cite{F78} established the sharp
range \(n\ge(t+1)(k-t+1)\) for \(t\ge15\) and, in the same paper,
proposed a conjecture covering all \(n,k,t\). 
In 1997, Ahlswede and Khachatrian~\cite{AK} settled Frankl's
conjecture in their celebrated Complete Intersection Theorem.

Erd\H{o}s, Ko and Rado~\cite{EKR} also asked how large a
\(t\)-intersecting family in \(2^{[n]}\) can be. Katona~\cite{Kat}
settled this non-uniform problem just three years later.
In between the uniform and non-uniform variants, there is a very natural $p$-biased variant. For \(0<p<1\), the \emph{\(p\)-biased
measure} of a family \(\F\subseteq 2^{[n]}\) is
\[
    \mu_p(\F)=\sum_{F\in\F}p^{|F|}(1-p)^{n-|F|}.
\]
Note that \(\mu_{1/2}(\F)=|\F|/2^n\), so \(p=1/2\) corresponds to
the usual counting problem on \(2^{[n]}\). On the other hand,
for \(p=k/n\) most of the measure is concentrated on the layer
\(\binom{[n]}k\) and the neighbouring layers. Since all sets
in a given layer have the same weight, it is natural to expect the
answers to the \(k\)-uniform and the \(k/n\)-biased problems to be
similar.
Filmus~\cite{Fi} proved the \(p\)-biased analogue of the
Ahlswede--Khachatrian theorem for all \(0<p<1\).

The same families appear in all three answers and have a natural
generalization to arbitrary \(r\). For each integer
\(0\le d\le(n-t)/r\), put
\[
    \K_d=\{F\subseteq[n]:|F\cap[t+rd]|\ge t+(r-1)d\}.
\]
Each member of \(\K_d\) misses at most \(d\) points of \([t+rd]\),
so any \(r\) members have at least \(t\) common points on this initial segment.
We call the families \(\K_d\) the \emph{Frankl families}.

Erd\H{o}s and Frankl conjectured in 1976 that one of the families
\(\K_d\) has maximum size among all \(r\)-wise \(t\)-intersecting
families in \(2^{[n]}\)~\cite[p.~73]{F76}. The analogous conjecture
for the families \(\K_d\cap\binom{[n]}k\) goes back to Frankl's
1977 thesis~\cite{F77} (see also~\cite[Conjecture~1.2]{FW}
and~\cite[Conjecture~2]{FK}). Frankl and Tokushige~\cite{FT02,FT03}
introduced the \(p\)-biased problem, and in 2005
Tokushige~\cite[Conjecture~2]{Tok05} conjectured that one of the
families \(\K_d\) maximizes \(\mu_p\).

Over the past fifty years, many special cases of these conjectures
have been settled (see, e.g.,~\cite{F76S,FW,FW3,T23}).
The four papers~\cite{F91,F19,T3,T4} alone run to over a hundred pages.
Very recently, while we were working on the problem, in a concurrent work  Frankl, Wang, Yang and Zhang~\cite{FWYZ} proved
the non-uniform counting conjecture for all \(r\ge5\).

We prove the following theorem by a short unified argument,
recovering this bound and many earlier bounds in all three settings.

\begin{theorem}\label{thm:main}
Let \(r\ge 2\) and \(n\ge t\ge 1\) be integers, and let
\(\F\) be an \(r\)-wise \(t\)-intersecting family.
\begin{enumerate}
    \item[(i)] If $\F\subset 2^{[n]}$ and \(0<p\le 1/2\), then
    \[
        \mu_p(\F)\le \max_{0\le d\le (n-t)/r}\mu_p(\K_d).
    \]
    \item[(ii)] If \(\F\subseteq\binom{[n]}{k}\), 
    \(t\le k\le n\) and \(n\ge 2k-t+3-r\), then
    \[
        |\F|\le \max_{0\le d\le (n-t)/r}
        \left|\K_d\cap\binom{[n]}{k}\right|.
    \]
\end{enumerate}
\end{theorem}
We note that  standard considerations also allow to characterize all extremal families, which (in almost all cases) must be isomporphic to $\K_d$. However, it has become a common place in the literature and we decided to avoid it for brevity (and to tire the reader). 

We also note that even the $r=2$ case of our result is of interest, since it gives a new  proof of the Ahlswede-Khachatrian theorem, which is arguably simpler than the previous proofs and treats the $p$-biased and uniform case simultaneously. For convenience, we spell it out separately in Section...

\section{Proof of the main theorem}\label{sec:main}

Let \(X\subseteq[n]\) be a random set with the following distribution: for part~(i) include each point
into \(X\) independently with probability \(p\); in part~(ii) choose
\(X\) uniformly from \(\binom{[n]}k\). In both cases it suffices to prove
\(\Prb(X\in\F)\le\max_d B_d\).

It will be convenient for us to work with complements. The complements
of any \(r\) members of \(\F\) have union of size at most \(n-t\).
Motivated by the extremal examples and the consequences of shifting, we introduce the following notions. For $m$ satisfying \(t\le m\le n\), we call a family
\(\G\subseteq 2^{[m]}\) \emph{admissible} if
\begin{equation}\label{eq:union}
    |G_1\cup\cdots\cup G_r|\le m-t
    \qquad\text{for all }G_1,\ldots,G_r\in\G.
\end{equation}
Put \(D_m=[m]\setminus X\) and define the weight of \(\G\) by
\(W_m(\G)=\Prb(D_m\in\G)\).
The distribution of \(X\) on \([n]\) stays fixed as \(m\) varies.
In particular, \(\G_n=\{[n]\setminus F:F\in\F\}\) is admissible and
\[
    W_n(\G_n)=\Prb(X\in\F),\qquad B_d=\Prb(|D_{t+rd}|\le d).
\]

\smallskip\noindent
\emph{Shifting.}
In bounding \(W_m(\G)\) from above we may assume that \(\G\) is
\emph{shifted to the right}. That is, if \(G=\{g_1<\cdots<g_s\}\in\G\)
and \(G'=\{g'_1<\cdots<g'_s\}\subseteq[m]\) satisfy \(g_i\le g'_i\)
for all \(i\), then \(G'\in\G\). Indeed, shifting the complements
preserves admissibility and the number of sets of each size, hence
also \(W_m(\G)\) (see~\cite{F87} and~\cite[Fact~2.1]{GMPS}).
Adjoining all subsets of members of \(\G\) preserves admissibility
and shiftedness and cannot decrease the weight, so we may also
assume that \(\G\) is a \emph{downset}.
When projecting onto an initial segment, we can thus move repeated
points to unused positions beyond the segment without leaving \(\G\).

In Section~\ref{sec:comparison}, we prove the following
technical lemma.

\begin{lemma}\label{lemma_order}
For every integer $d$, \(1\le d\le(n-t)/r\), if \(B_d>B_{d-1}\), then
\(B_0<B_1<\cdots<B_d\).
\end{lemma}

The main idea of our proof is to project an admissible family
onto fewer coordinates while keeping control of its measure. The following lemma makes this precise.

\begin{lemma}[Projection lemma]\label{lem:projection}
Let \(m\) be an integer with \(t+r<m\le n\). Choose the integer
\(d\ge2\) such that
\(N:=t+r(d-1)<m\le t+rd\).
For every admissible family \(\G\subseteq 2^{[m]}\) there is an
admissible family \(\HH\subseteq 2^{[N]}\) such that
\begin{equation}\label{eq:projection}
    W_m(\G)-W_N(\HH)\le
    \begin{cases}
        0,&m<N+r,\\
        \max\{0,B_d-B_{d-1}\},&m=N+r.
    \end{cases}
\end{equation}
\end{lemma}

\begin{proof}[Proof of Theorem~\ref{thm:main}]
We prove by induction on \(m\) that every admissible
\(\G\subseteq 2^{[m]}\), \(t\le m\le n\), satisfies
\[
    W_m(\G)\le\max_{0\le j\le(m-t)/r}B_j.
\]
Taking \(m=n\) and \(\G=\G_n\) gives the theorem.

Suppose first that \(t\le m\le t+r\), and put
\(U=\bigcup_{G\in\G}G\). If \(|U|\le m-t\), choose a \(t\)-set
\(T\subseteq[m]\setminus U\). Then \(D_m\in\G\) implies
\(T\subseteq X\), so \(W_m(\G)\le\Prb(T\subseteq X)=B_0\).
Next, assume that \(|U|>m-t\). By~\eqref{eq:union}, we need more
than \(r\) members of \(\G\) to cover any \(m-t+1\) points of \(U\).
For each of these points we can choose a member containing it,
giving a cover by at most \(m-t+1\) members. Thus
\(r<m-t+1\), equivalent to $m\ge t+r$. Thus \(m=t+r\) and the right-hand side of \eqref{eq:union} is $r$. Next, each of the sets $G\in \G$  must have size at most $1$, otherwise, starting from $G$ and adding at most one set per new point, we can get $r$ sets that have union at least $r+1$, a contradiction.
 Hence every member of
\(\G\) has size at most one, and
\(W_m(\G)\le\Prb(|D_{t+r}|\le1)=B_1\).

For \(m>t+r\), take \(d,N,\HH\) as in Lemma~\ref{lem:projection}.
By induction \(W_N(\HH)\le\max_{0\le j<d}B_j\).
This suffices unless \(m=N+r\) and \(B_d>B_{d-1}\).
In that case Lemma~\ref{lemma_order} gives \(W_N(\HH)\le B_{d-1}\),
so \eqref{eq:projection} gives \(W_m(\G)\le B_d\).
\end{proof}

We prove Lemma~\ref{lem:projection} in Sections~\ref{sec:tests}--\ref{sec:comparison}
and finish with the proof of Lemma~\ref{lemma_order}.

\section{A preliminary random projection}\label{sec:tests}

We say that \(P_1,\ldots,P_r\subseteq[N]\) form a \emph{bad tuple} if
\begin{equation}\label{eq:tuple}
    |P_1\cup\cdots\cup P_r|>N-t.
\end{equation}
Thus a family on \([N]\) is admissible if and only if it contains
no bad tuple.

Recall the parameters of Lemma~\ref{lem:projection}. For an integer
\(d\ge2\) we put \(N=t+r(d-1)\) and consider \(m\le n\) with
\(N<m\le N+r\), so that \(d=\lceil(m-t)/r\rceil\).
Let \(\G\subseteq2^{[m]}\) be admissible. As explained in
Section~\ref{sec:main}, we may assume that \(\G\) is a downset
shifted to the right.

We split each \(G\in\G\) into its \emph{prefix} and its \emph{suffix},
\[
    G_{\mathrm{pref}}=G\cap[N],\qquad
    G_{\mathrm{suff}}=G\setminus[N].
\]
Write \(S=\{N+1,\ldots,m\}\) for the last \(m-N\) points.
Since \(\G\) is a downset, its prefixes form the family
\(\G\cap 2^{[N]}\). Simply keeping all these prefixes can only
increase the weight, but it may create bad tuples. The following
observation of Frankl~\cite{F91} (see also~\cite[Lemma~8]{F19})
shows how the suffixes restrict which tuples can be bad.

\begin{claim}\label{cl:completion}
If \(G_1,\ldots,G_r\in\G\) and their prefixes form a bad tuple, then
\begin{equation}\label{eq:completion}
    \sum_{i=1}^r |G_{i,\mathrm{pref}}|
    +\left|\bigcup_{i=1}^r G_{i,\mathrm{suff}}\right|\le m-t.
\end{equation}
\end{claim}

\begin{proof}
For each point occurring in several prefixes, keep one occurrence
and shift each of the others to a different unused point of \(S\).
Such a point is always available. Indeed, the union of the prefixes
stays unchanged, so covering \(S\) would give a union of size greater
than \((N-t)+|S|=m-t\), contrary to~\eqref{eq:union}. The final union
has size equal to the left-hand side of~\eqref{eq:completion}.
\end{proof}

In particular, if \(P_1,\ldots,P_r\) form a bad tuple, then any
completions \(P_i\cup A_i\in\G\) with \(A_i\subseteq S\) must leave
at least \(\sum_i|P_i|-(N-t)>0\) points of \(S\) uncovered.

\subsection*{Constructing the random projection}

Call a prefix \emph{large} if it has size at least \(d\), and
\emph{small} otherwise. We shall complete all prefixes of a given
size with the same random suffix and keep those whose completions
belong to \(\G\). We want to preserve the weight in expectation
and to rule out bad tuples containing both large and small prefixes.

Recall that \(D_m=[m]\setminus X\) has prefix \(D_N=[N]\setminus X\)
and suffix \(S\setminus X\). Call \(i\) \emph{possible} if
\(\Prb(|D_N|=i)>0\). For each possible \(i\), let \(Y_i\) have the
distribution of \(S\setminus X\) conditional on \(|D_N|=i\).
We choose these suffixes jointly, independently of \(X\), and put
\[
    \HH_0=\{P\subseteq[N]: |P|\text{ is possible and }P\cup Y_{|P|}\in\G\}.
\]
Permuting \([N]\) preserves the law of \(X\), fixes \(S\setminus X\)
and can take any \(i\)-set to any other. Thus \(Y_i\) has the law of
\(S\setminus X\) given \(D_N=P\) for every \(P\in\binom{[N]}i\). Hence
\begin{equation}\label{eq:resample}
    (D_N,D_N\cup Y_{|D_N|})\ \stackrel{\mathrm{law}}{=}\ (D_N,D_m),
\end{equation}
and hence
\begin{equation}\label{eq:testweight}
    \E W_N(\HH_0)=\Prb(D_N\cup Y_{|D_N|}\in\G)=W_m(\G).
\end{equation}

To choose the \(Y_i\) jointly, recall that the suffixes completing a
bad tuple in \(\G\) must miss some point of \(S\). We therefore take
the suffixes for large and small prefixes from opposite ends of a
common ordering to maximize their union. Give the points
\(x\in\{N+1,\ldots,n\}\) independent uniform labels \(U_x\) in \((0,1)\).

\smallskip\noindent
\emph{Part (i).}
Each point of \(S\) is missing from \(X\) independently with
probability \(1-p\), irrespective of \(D_N\). Take
\[
    Y_i=\begin{cases}
        \{x\in S:U_x\le 1-p\},&i\ge d,\\
        \{x\in S:U_x>p\},&i<d.
    \end{cases}
\]
Since \(p\le1-p\), we have \(Y_i\cup Y_j=S\) whenever \(i\ge d>j\).

\smallskip\noindent
\emph{Part (ii).}
Since \(X\) is a uniform \(k\)-set, given \(|D_N|=i\) the remaining
\(\ell_i=n-k-i\) points outside \(X\) form a uniform \(\ell_i\)-subset
of \(\{N+1,\ldots,n\}\). Order all \(n-N\) points by increasing label.
Take the first \(\ell_i\) points if \(i\ge d\) and the last \(\ell_i\)
otherwise, and intersect this set with \(S\) to obtain \(Y_i\).

For the deletion step in Section~\ref{sec:deletion} we record a property
common to both parts. If \(d\) is possible, every point missed by
\(Y_d\) belongs to every suffix used for a small prefix, i.e.,
\begin{equation}\label{eq:cover}
    S\setminus Y_d\subseteq Y_j\qquad(j<d,\ j\text{ possible}).
\end{equation}
We have seen this in part~(i). In part~(ii) the first \(\ell_d\)
positions cover at least half the ordering, rounded down, since
\begin{equation}\label{eq:balance}
    2\ell_d+1-(n-N)=(n-2k+t+r-3)+(r-2)(d-2)\ge0.
\end{equation}
For \(j<d\) we take \(\ell_j\ge\ell_d+1\) points from the other end.
Thus \(\ell_d+\ell_j\ge n-N\), so the two segments cover the entire
ordering.

\begin{claim}\label{cl:mixed}
In a bad tuple from \(\G\cap2^{[N]}\), a large and a small prefix
cannot both lie in \(\HH_0\).
\end{claim}

\begin{proof}
Suppose that \(P_1,P_2\in\HH_0\) in such a tuple \((P_1,\ldots,P_r)\),
where \(i=|P_1|\ge d>j=|P_2|\). Replace any empty prefix among
\(P_3,\ldots,P_r\) by \(P_1\), leaving the union unchanged.
Apply Claim~\ref{cl:completion} to the members
\(P_1\cup Y_i,P_2\cup Y_j,P_3,\ldots,P_r\) of \(\G\).
Then \(Y_i\cup Y_j\ne S\), ruling out part~(i), and
\[
    i+j+|Y_i\cup Y_j|\le m-t-\sum_{s=3}^r|P_s|\le m-t-r+2.
\]
In part~(ii) the two segments are disjoint, since otherwise they
cover the whole ordering. At most \(n-m\) of their points lie outside
\(S\). Using \(n\ge 2k-t+3-r\), we get
\[
    i+j+|Y_i\cup Y_j|
    \ge i+j+\ell_i+\ell_j-(n-m)
    =m+n-2k\ge m-t-r+3,
\]
a contradiction.
\end{proof}

\filbreak
\subsection*{The remaining obstruction}

Since \(\G\) is a downset, \(\HH_0\subseteq\G\cap2^{[N]}\).
Suppose that \((P_1,\ldots,P_r)\) is a bad tuple in \(\HH_0\).
Since \(|P_1\cup\cdots\cup P_r|>N-t=r(d-1)\), at least one \(P_i\)
is large. Claim~\ref{cl:mixed} then implies that all \(P_i\) are large.
For any \(A_i\subseteq S\) with \(P_i\cup A_i\in\G\),
Claim~\ref{cl:completion} gives
\[
    rd\le\sum_{i=1}^r|P_i|
    \le m-t-\left|\bigcup_{i=1}^r A_i\right|\le m-t\le rd.
\]
Thus \(m=N+r\), each \(P_i\) has size \(d\), and no \(P_i\) can be
extended in \(\G\) by even one point of \(S\).

In particular, if \(m<N+r\) or \(d\) is not a possible size, then
\(\HH_0\) is always admissible. Taking an outcome of at least average
weight in~\eqref{eq:testweight} proves Lemma~\ref{lem:projection}
in these cases.

\section{Selecting and deleting prefixes}\label{sec:deletion}

We are left with \(m=N+r=t+rd\) and \(\Prb(|D_N|=d)>0\).
By Section~\ref{sec:tests}, every bad tuple in \(\HH_0\) consists
entirely of \(d\)-sets that cannot be extended in \(\G\) by any
point of \(S\). Deleting all such sets would make \(\HH_0\)
admissible, but might cost too much weight. In fact, when
\(B_d\le B_{d-1}\), Lemma~\ref{lem:projection} allows no loss at all.

Consider first the example \(\G=\{G\subseteq[m]:|G|\le d\}\).
Here we can add to \(\HH_0\) all prefixes of size at most \(d\)
and then delete all \(d\)-sets. This gives the family of all sets
of size at most \(d-1\) on \([N]\), of weight \(B_{d-1}\), while
\(W_m(\G)=B_d\). We imitate this operation on the prefixes for which
\(\G\) agrees with this example.

\smallskip\noindent
\emph{Adding pure prefixes.}
For \(P\subseteq[N]\) put \(h(P)=d-|P|\).
Call \(P\) \emph{pure} if \(|P|\le d\) and
\[
    P\cup A\in\G\quad\Longleftrightarrow\quad |A|\le h(P)
    \qquad\text{for every }A\subseteq S.
\]
In particular, the pure \(d\)-sets are exactly the \(d\)-sets in
\(\G\cap2^{[N]}\) that cannot be extended by a point of \(S\).
Let \(\mathcal P\) consist of all pure prefixes, including those
of weight zero, and put \(\HH_1=\HH_0\cup\mathcal P\).
Taking \(A=\varnothing\) shows that \(\HH_1\subseteq\G\cap2^{[N]}\).

When \(D_N\) is pure, it fails the test for membership in \(\HH_0\)
precisely when \(|D_N\cup Y_{|D_N|}|>d\). Thus~\eqref{eq:resample}
and~\eqref{eq:testweight} give
\begin{equation}\label{eq:gain}
    \E W_N(\HH_1)-W_m(\G)
    =\Prb(D_N\in\mathcal P,\ |D_m|>d).
\end{equation}

\smallskip\noindent
\emph{Which deletions can we afford?}
On the event in~\eqref{eq:gain}, the first \(d\) points of \(D_m\)
form a \(d\)-set whose prefix is pure. At most \(r-1\) of these
points lie in \(S\), since the \((d+1)\)-st point also lies in \(S\).

Now mark a set \(T\subseteq[N]\) of fewer than \(r\) points.
If we replace the marked points of \([N]\) by distinct points of
\(S\), each \(d\)-set \(E\subseteq[N]\) becomes a \(d\)-set with
prefix \(E\setminus T\). This suggests allowing one deletion for
each \(E\) with \(E\setminus T\) pure. The same count of \(d\)-sets
with pure prefixes will then control both the gain and the cost
of the deletions, as we show in Section~\ref{sec:comparison}.

\smallskip\noindent
\emph{The deletion rule.}
For each \(E\in\binom{[N]}d\) with \(E\setminus T\) pure,
choose a largest member of
\begin{equation}\label{eq:delete}
    \{P\in\mathcal P:E\setminus T\subseteq P\subseteq E\},
\end{equation}
breaking ties arbitrarily. Delete all chosen prefixes simultaneously
from \(\HH_1\) to obtain \(\HH\). For \(T=\varnothing\) this simply
deletes all pure \(d\)-sets. In general a pure \(d\)-set \(E\)
survives precisely when \(E\setminus T\) is not pure.

To see why we choose a largest member, suppose \(T=\{x\}\).
For a pure \((d-1)\)-set \(P\) avoiding \(x\), the rule for
\(E=P\cup\{x\}\) deletes \(E\) if it is pure and \(P\) otherwise.
Thus if \(P\) survives, we can add \(x\) to it and still have a
pure prefix. In Section~\ref{sec:admissibility} we use this idea
to redistribute the marked points of a bad tuple.

\filbreak
\smallskip\noindent
\emph{Choosing the marked points.}
We shall see in Section~\ref{sec:admissibility} that any small
\(P\in\HH_0\) in a bad tuple in \(\HH\) satisfies \(d-|P|\le |T|\).
We therefore want to complete every small \(P\in\HH_0\) by any
set of at most \(|T|\) points of \(S\). Here we use~\eqref{eq:cover}.

Let \(S_s=\{N+1,\ldots,N+s\}\) for \(0\le s\le r\) and put
\[
    \rho=\max\{s:0\le s\le r,\ S_s\cap Y_d=\varnothing\}.
\]
Thus \(\rho\) is the length of the initial segment of \(S\) missed
by \(Y_d\) in the natural order, with \(\rho=r\) if \(Y_d=\varnothing\).
For \(a=|T|\le\rho\) and every small \(P\in\HH_0\) we have
\(S_a\subseteq S\setminus Y_d\subseteq Y_{|P|}\), so \(P\cup S_a\in\G\).
Since \(S_a\) consists of the first \(a\) points of \(S\), shifting
and downward closure give
\begin{equation}\label{eq:initial}
    P\cup A\in\G\qquad\text{for all }A\subseteq S,\quad |A|\le a.
\end{equation}

Among all \(T\subseteq[N]\) with \(|T|\le\rho\) and \(|T|<r\),
choose one minimizing the number of \(d\)-sets \(E\subseteq[N]\)
for which \(E\setminus T\) is pure. Each such \(E\) accounts
for at most one deletion, and each deleted prefix has weight at
most that of a \(d\)-set, as we verify in Section~\ref{sec:comparison}.

\section{Admissibility of the projected family}\label{sec:admissibility}

We first show that any bad tuple surviving the deletions would
consist entirely of pure prefixes. We then redistribute the marked
points of such a tuple to show that one of its members must have
been deleted.

\begin{claim}\label{cl:pure}
Let \((P_1,\ldots,P_r)\) be a bad tuple in \(\G\cap 2^{[N]}\).
\begin{enumerate}
    \setlength{\itemsep}{2pt}
    \setlength{\parsep}{0pt}
    \item[(i)] Suppose that for every \(i\in[r]\),
    \begin{equation}\label{eq:complete}
        P_i\cup A\in\G
        \qquad\text{for all } A\subseteq S\text{ with }|A|\le h(P_i).
    \end{equation}
    Then every \(P_i\) is pure.
    \item[(ii)] If each \(P_i\) is contained in a pure prefix,
    then every \(P_i\) is pure.
\end{enumerate}
\end{claim}

\begin{proof}
\textup{(i)} Fix \(j\in[r]\) and \(A_j\subseteq S\) with \(P_j\cup A_j\in\G\).
Start with all other suffixes empty. For each \(i\ne j\) with
\(|P_i|<d\), add unused points of \(S\) to \(A_i\) until
\(|P_i\cup A_i|=d\). Each addition is allowed by~\eqref{eq:complete}.
We cannot run out of points, since covering \(S\) would contradict
\eqref{eq:union} for a bad tuple.

The suffixes are pairwise disjoint and every set other than the
\(j\)-th has size at least \(d\). Claim~\ref{cl:completion} gives
\[
    |P_j\cup A_j|+(r-1)d
    \le\sum_{i=1}^r|P_i\cup A_i|\le rd.
\]
Taking \(A_j=\varnothing\) gives \(|P_j|\le d\), and in general
\(|A_j|\le h(P_j)\). Together with~\eqref{eq:complete} this proves
that \(P_j\) is pure.

\smallskip\noindent
\textup{(ii)} By~(i), it suffices to check that the property
in~\eqref{eq:complete} is inherited by subsets of a pure prefix.
Suppose \(|P|\le d\), \(P\) has this property and \(x\in P\). The only new
suffixes to consider for \(P\setminus\{x\}\) have size \(h(P)+1\),
since \(\G\) is a downset. For any such suffix \(A\), choose \(y\in A\)
and shift \(x\) to \(y\) in \(P\cup(A\setminus\{y\})\in\G\).
\end{proof}

\begin{claim}\label{cl:survive}
If \((P_1,\ldots,P_r)\) is a bad tuple in \(\HH\), then every \(P_i\) is pure.
\end{claim}

\begin{proof}
By Claim~\ref{cl:pure}(i), it suffices to verify~\eqref{eq:complete}
for the small prefixes. Those added to \(\HH_0\) are pure by definition.
Suppose then that \(P_1\in\HH_0\) is small.

By Claim~\ref{cl:mixed}, no large prefix in the tuple belongs to
\(\HH_0\). Thus each large prefix is a pure \(d\)-set and meets
\(T\), since otherwise it would have been deleted by~\eqref{eq:delete}.
Consequently \(|P_i\setminus T|\le d-1\) for all \(i\), and
\[
    r(d-1)<\left|\bigcup_{i=1}^r P_i\right|
    \le |P_1|+|T|+\sum_{i=2}^r|P_i\setminus T|
    \le |P_1|+|T|+(r-1)(d-1).
\]
Thus \(h(P_1)=d-|P_1|\le |T|\), so~\eqref{eq:initial} gives
\eqref{eq:complete} for \(P_1\).
\end{proof}

\filbreak
\begin{claim}\label{cl:admissible}
The family \(\HH\) is admissible for every outcome.
\end{claim}

\begin{proof}
Suppose that \(\HH\) contains a bad tuple \((P_1,\ldots,P_r)\).
By Claim~\ref{cl:survive}, all its members are pure. We will find
an \(i\) such that
\[
    |P_i|=d\qquad\text{and}\qquad P_i\setminus T\in\mathcal P.
\]
This suffices, since the deletion rule for \(E=P_i\) would have
deleted \(P_i\).

For each marked point occurring in the tuple, keep it in just one
of the prefixes containing it. Denote the resulting prefixes by
\(P'_1,\ldots,P'_r\). Their union is unchanged, so they still form
a bad tuple. Although they need no longer belong to \(\HH\), they
are pure by Claim~\ref{cl:pure}(ii). Put
\[
    I=\{i:|P'_i|=d\},\qquad
    J=\{j:P'_j\cap T=\varnothing\}.
\]
For \(i\in I\) we have \(P'_i=P_i\), so \(P'_i\) must meet \(T\).
In particular \(I\cap J=\varnothing\). For \(j\in J\) we have
\(P'_j=P_j\setminus T\).

We would like to move all marked points of some \(P'_i\), \(i\in I\),
to distinct prefixes indexed by \(J\), keeping each enlarged prefix
inside a pure one. For \(j\in J\), let
\[
    Z_j=\{x\in T:\text{no pure prefix contains }P'_j\cup\{x\}\}.
\]
The example with one marked point in Section~\ref{sec:deletion}
suggests the bound \(|Z_j|<h(P_j)\). Indeed, \(Z_j\cap P_j=\varnothing\)
since \(P_j\) is pure. If \(|Z_j|\ge h(P_j)\), add \(h(P_j)\)
points of \(Z_j\) to \(P_j\) to obtain a \(d\)-set \(E\). Then
\(E\setminus T=P'_j\) is pure. Every pure prefix between \(P'_j\)
and \(E\) avoids the added points, so \(P_j\) is the unique largest
one. This would force the deletion of \(P_j\) by~\eqref{eq:delete}.

Consequently,
\[
    \left|\bigcup_{j\in J} Z_j\right|
    \le\sum_{j\in J}|Z_j|
    \le\sum_{j\notin I}(d-1-|P'_j|)
    =r(d-1)+|I|-\sum_{j=1}^r|P'_j|<|I|,
\]
where the last inequality holds because the tuple is bad.
The sets \(P'_i\cap T\), \(i\in I\), are disjoint, so some
\(P'_i=P_i\) with \(i\in I\) avoids \(\bigcup_{j\in J}Z_j\).

There are enough indices in \(J\) to receive its marked points.
Indeed, each of the other \(r-|J|-1\) prefixes meeting \(T\)
uses a different point of \(T\setminus P_i\), so
\[
    |P_i\cap T|\le |T|-(r-|J|-1)\le |J|.
\]
Move each \(x\in P_i\cap T\) to a distinct \(P'_j\) with \(j\in J\).
Since \(x\notin Z_j\), the enlarged prefix lies in a pure prefix.
The union is unchanged and all members of the new tuple are contained
in pure prefixes. Claim~\ref{cl:pure}(ii) now gives
\(P_i\setminus T\in\mathcal P\), as desired.
\end{proof}

\section{Comparison with consecutive candidates}\label{sec:comparison}

Return to the example at the start of Section~\ref{sec:deletion}.
Adding all prefixes of size at most \(d\) increases the weight from
\(B_d\) to \(\Prb(|D_N|\le d)\). Deleting the \(d\)-sets then leaves
weight \(B_{d-1}\). We shall compare gains and costs separately for
this example and for \(\G\), counting according to the position
of the \((d+1)\)-st point missing from \(X\).

\smallskip\noindent
\emph{The two candidates.}
For this count take any \(d\ge1\) with \(m=t+rd\le n\), and put
\(N=m-r\). Write \(\pi_i=\Prb(D_N=P)\) for the weight of any
fixed \(P\in\binom{[N]}i\). For \(0\le s\le r\) and any fixed
\(E\in\binom{[N+s]}d\),
let
\[
    w_s=w_s(d)=
    \begin{cases}
        \Prb(D_{N+s}=E,\ N+s+1\notin X),&s<r,\\
        \Prb(D_m=E),&s=r.
    \end{cases}
\]
By symmetry the choice of \(E\) is immaterial. If
\(|D_N|\le d<|D_m|\), then the \((d+1)\)-st missing point is
\(N+s+1\) for some \(0\le s<r\). The preceding \(d\) missing points
can form any \(d\)-subset of \([N+s]\). Hence
\[
    \Prb(|D_N|\le d<|D_m|)=\sum_{s=0}^{r-1}\binom{N+s}d w_s.
\]
On the other hand, taking the same \(E\in\binom{[N]}d\) for all \(s\)
gives \(\sum_{s=0}^r w_s=\Prb(D_N=E)=\pi_d\). Indeed, we have
partitioned the event \(D_N=E\) according to the first missing point
of \(S=[m]\setminus[N]\), with \(s=r\) if there is none.

Subtracting the cost of deleting the \(d\)-sets from the gain gives
\begin{equation}\label{eq:difference}
\begin{aligned}
    B_{d-1}-B_d
    &=\Prb(|D_N|\le d<|D_m|)-\Prb(|D_N|=d)\\
    &=\sum_{s=0}^{r-1} w_s
    \left(\binom{N+s}d-\binom Nd\right)-w_r\binom Nd.
\end{aligned}
\end{equation}

\smallskip\noindent
\emph{The gain from adding pure prefixes.}
We return to the projection, so \(d\ge2\) and \(\pi_d>0\).
For the gain in~\eqref{eq:gain} we count the same event
\(|D_N|\le d<|D_m|\), now requiring \(D_N\) to be pure.
If the first \(d\) missing points form \(E\), then \(D_N=E\cap[N]\)
on this event. Thus
\[
    \Prb(D_N\in\mathcal P,\ |D_m|>d)
    =\sum_{s=0}^{r-1}w_s
    \left|\left\{E\in\binom{[N+s]}d:E\cap[N]\in\mathcal P\right\}\right|.
\]
Let \(b_s\) be the minimum fraction of \(d\)-sets that lead to a
deletion when we may mark at most \(s\) points. Thus
\begin{equation}\label{eq:budget}
    b_s=
    \min_{\substack{T\subseteq[N]\\ |T|\le s,\ |T|<r}}
    \frac{\bigl|\{E\in\binom{[N]}d:E\setminus T\in\mathcal P\}\bigr|}
         {\binom Nd}
    \qquad(0\le s\le r).
\end{equation}
Since we take a minimizing \(T\) for \(s=\rho\) and each \(d\)-set
accounts for at most one deletion, we have
\begin{equation}\label{eq:cost}
    |\HH_1\setminus\HH|\le b_\rho\binom Nd.
\end{equation}
The same numbers \(b_s\) give a lower bound for the gain.

\begin{claim}\label{cl:gain}
For \(0\le s<r\), at least a fraction \(b_s\) of the \(d\)-sets
\(E\subseteq[N+s]\) satisfy \(E\cap[N]\in\mathcal P\).
\end{claim}

\begin{proof}
Fix \(Q\in\binom{[N+s]}N\). We can obtain \(Q\) from \([N]\)
by replacing the points of \(T=[N]\setminus Q\) by the points of
\(Q\setminus[N]\) in any fixed order. Under this bijection, each
\(P\in\binom{[N]}d\) corresponds to an \(E\in\binom Qd\) with
\(E\cap[N]=P\setminus T\). Since \(|T|\le s\), the definition
of \(b_s\) gives the desired fraction in every \(Q\).
Averaging over \(Q\) proves the claim, since each \(d\)-set belongs
to the same number of such \(Q\).
\end{proof}

\begin{proof}[Conclusion of the proof of Lemma~\ref{lem:projection}]
By~\eqref{eq:gain} and Claim~\ref{cl:gain},
\begin{equation}\label{eq:gain-bound}
    \E W_N(\HH_1)-W_m(\G)
    \ge\sum_{s=0}^{r-1} b_s w_s\binom{N+s}d.
\end{equation}
We now estimate the cost of the deletions. Every deleted prefix
has size at most \(d\), and \(\pi_i\le\pi_d\) for \(i\le d\).
Indeed, in part~(i), \(\pi_i=(1-p)^i p^{N-i}\)
and \(p\le1-p\). In part~(ii), writing \(\ell_i=n-k-i\), we have
\[
    \pi_i=\binom{n-N}{\ell_i}\bigg/\binom nk,\qquad
    \ell_i\ge\ell_d\ge\frac{n-N-1}{2}
\]
by~\eqref{eq:balance}. The numerator is nonincreasing in \(\ell_i\)
in this range, with value zero for \(\ell_i>n-N\).

Given \(D_N=E\) for a fixed \(E\in\binom{[N]}d\), the suffix
\(S\setminus X\) has the distribution of \(Y_d\). Thus the same
partition of \(D_N=E\) as above gives
\[
    \pi_d\Prb(\rho=s)=w_s\qquad(0\le s\le r).
\]
By~\eqref{eq:cost},
\[
    \E W_N(\HH_1\setminus\HH)
    \le \pi_d\binom Nd\E b_\rho
    =\sum_{s=0}^r b_s w_s\binom Nd.
\]
Subtracting this bound from~\eqref{eq:gain-bound} gives the terms of
\eqref{eq:difference} weighted by the \(b_s\)'s. Only the last term
can be negative. Every \(T\) allowed for \(s\) is also allowed for
\(r\), so \(0\le b_r\le b_s\le1\). It follows that
\[
\begin{aligned}
    \E W_N(\HH)-W_m(\G)
    &\ge\sum_{s=0}^{r-1} b_s w_s
         \left(\binom{N+s}d-\binom Nd\right)-b_r w_r\binom Nd\\
    &\ge b_r(B_{d-1}-B_d)\ge\min\{0,B_{d-1}-B_d\}.
\end{aligned}
\]
By Claim~\ref{cl:admissible}, \(\HH\) is admissible for every outcome.
An outcome of at least average weight therefore satisfies~\eqref{eq:projection}.
\end{proof}

\begin{proof}[Proof of Lemma~\ref{lemma_order}]
It suffices to show that \(B_d>B_{d-1}\) implies
\(B_{d-1}>B_{d-2}\) whenever \(d\ge2\).
As in the proof of Claim~4 in~\cite{Tok}, we compare the weights
of the two set differences.

Suppose \(B_d>B_{d-1}\), and put \(m=t+rd\), \(N=m-r\).
By~\eqref{eq:difference}, \(w_r>0\) and
\begin{equation}\label{eq:rise}
    \sum_{s=1}^{r-1}\frac{w_s}{w_r}
    \left(\frac{\binom{N+s}d}{\binom Nd}-1\right)<1.
\end{equation}
We show that neither factor in any summand increases when we
replace \(d\) by \(d-1\).

Fix \(E\in\binom{[N]}d\). Since \(w_r>0\), the event \(D_m=E\)
has positive probability. For \(1\le i<r\) put
\[
    p_i=\Prb(N+i+1\in X\mid D_{N+i}=E)
    =\begin{cases}
        p,&\text{in part~(i)},\\[2pt]
        1-\dfrac{\ell_d}{n-N-i},&\text{in part~(ii)},
    \end{cases}
\]
where \(\ell_d=n-k-d\). Indeed, in part~(ii) exactly \(\ell_d\) of
the remaining \(n-N-i\) points lie outside \(X\).
Since \(i\ge1\) and \(2\ell_d\ge n-N-1\) by~\eqref{eq:balance},
we have \(0<p_i\le1/2\) in both cases. Given \(D_{N+s}=E\),
the next point is missing with probability \(1-p_s\), while all
remaining points up to \(m\) belong to \(X\) with probability
\(p_s\cdots p_{r-1}\). Thus
\[
    \frac{w_s}{w_r}
    =\frac{1-p_s}{p_s p_{s+1}\cdots p_{r-1}}\ge1
    \qquad(1\le s<r).
\]

In part~(i) this ratio is independent of \(d\). In part~(ii),
replacing \(d\) by \(d-1\) decreases \(N\) by \(r\) and increases
\(\ell_d\) by one. The condition \(w_r>0\) is equivalent to
\(0\le\ell_d\le n-N-r\), so \(w_r\) stays positive.
Each \(p_i\) can only increase, since
\[
    \frac{\ell_d+1}{n-N-i+r}\le\frac{\ell_d}{n-N-i}
    \qquad\text{as }\frac{\ell_d}{n-N-i}\ge\frac12\ge\frac1r.
\]
Hence the ratio \(w_s/w_r\) cannot increase.

For the second factor, observe first that \(w_s/w_r\ge1\)
and~\eqref{eq:rise} give
\[
    1>(r-1)\left(\frac{\binom{N+1}d}{\binom Nd}-1\right)
    =\frac{(r-1)d}{N+1-d}.
\]
Thus \(N+1>rd\), or equivalently \(t\ge r\). It follows that
every factor in the product
\[
    \frac{\binom{N+s}d}{\binom Nd}
    =\prod_{i=1}^s\left(1+\frac{d}{(r-1)d+t-r+i}\right)
\]
decreases when \(d\) is replaced by \(d-1\).
Consequently~\eqref{eq:rise} holds at \(d-1\) as well.
Applying~\eqref{eq:difference} at \(d-1\) gives \(B_{d-1}>B_{d-2}\).
\end{proof}

\paragraph{Use of AI.}
This research was done in conversation with ChatGPT.

\filbreak
\end{document}